\documentclass[11pt,a4paper]{article}
\usepackage[T1]{fontenc}
\usepackage[utf8]{inputenc}
\usepackage{lmodern}
\usepackage{amsmath,amssymb,amsthm,mathtools}
\usepackage{microtype}
\usepackage{tikz}
\usepackage[font=small,labelfont=bf]{caption}
\usepackage{booktabs,enumitem,needspace}
\usepackage[width=153mm,height=242mm,headheight=15pt,headsep=6mm,footskip=10mm]{geometry}
\usepackage{fancyhdr,xcolor}
\usepackage[unicode,hypertexnames=false,bookmarksnumbered,bookmarksopen,bookmarksopenlevel=1]{hyperref}
\definecolor{accent}{RGB}{173,65,22}
\definecolor{ink}{RGB}{29,65,87}
\hypersetup{pdfauthor={Zhou Longfei},pdftitle={Sharp Volume Contraction under Offset Cuts of John Ellipsoids},colorlinks=true,allcolors=ink}
\setlist[enumerate]{label=\textup{(\roman*)},leftmargin=2.2em,topsep=4pt,itemsep=3.5pt,parsep=0pt}
\newcommand{\arxiv}[1]{\href{https://arxiv.org/abs/#1}{arXiv:#1}}
\newcommand{\doi}[1]{\href{https://doi.org/#1}{doi:\nolinkurl{#1}}}
\newtheoremstyle{result}{10pt plus 2pt minus 2pt}{6pt plus 1pt minus 1pt}%
  {\itshape}{}{\bfseries}{.}{.55em}{}
\theoremstyle{result}
\newtheorem{thm}{Theorem}[section]
\newtheorem{lem}[thm]{Lemma}

\theoremstyle{definition}

\newcommand{\stage}[1]{\par\addvspace{.6\baselineskip}\Needspace{4\baselineskip}\noindent\emph{#1.}\enspace\ignorespaces}
\newcommand{\R}{\mathbb R}
\newcommand{\tr}{\operatorname{tr}}

\newcommand{\conv}{\operatorname{conv}}
\newcommand{\vol}{\operatorname{vol}}

\newcommand{\Id}{\mathbf{1}}
\newcommand{\byline}{Zhou Longfei}
\numberwithin{equation}{section}
\begin{document}
\thispagestyle{plain}
\begin{center}
{\LARGE\bfseries Sharp Volume Contraction under Offset Cuts\\ of John Ellipsoids\par}
\medskip
\renewcommand{\thefootnote}{\fnsymbol{footnote}}
{\large\byline\footnote{\href{mailto:longfei.gabriel.zhou@gmail.com}{\texttt{longfei.gabriel.zhou@gmail.com}}}\par}
\end{center}
\begin{abstract}
Let $w(K)$ be the volume of the John ellipsoid of a convex body $K\subset\mathbb R^n$.
Normalize this ellipsoid to the unit ball and retain the halfspace $H=\{x:v^\top x\le\eta\}$
with $\|v\|=1$ and $0\le\eta\le1$. For $n\ge2$ the sharp bound is
\[
 \frac{w(K\cap H)}{w(K)}
 \le \frac{1+\eta}{2}\left(\frac{n-\eta}{n-1}\right)^{(n-1)/2}.
\]
A regular simplex attains equality for every offset. For $\eta<1$ we characterize all
extremizers and determine their new John ellipsoid uniquely. The sharp bound uniform
in dimension is $(1+\eta)e^{(1-\eta)/2}/2$. The same profile gives the optimal
guarantee for a cut through a point of prescribed maximum error in the John metric.
\end{abstract}
\begingroup\small
\noindent\textbf{Keywords.} John ellipsoid, volume contraction, offset cut, contact points, cutting planes.\par
\noindent\textbf{Mathematics Subject Classification (2020).} 52A40, 52A20, 90C25.\par
\endgroup

\section{Introduction and main result}

When a cut misses the center of a maximum-volume inscribed ellipsoid,
how large can the new ellipsoid be? It can expand parallel to the cutting plane
even as its volume decreases.

Let $K\subset\R^n$ be compact and convex with nonempty interior.
Write $J(K)$ for its unique maximum-volume inscribed ellipsoid and
$w(K)=\vol_n J(K)$. Put $B=B_2^n$ and $\kappa_n=\vol_n B$. We use
\[
 E(c,A)=c+AB,\qquad A=A^\top\succ0,\qquad
 \vol_n E(c,A)=\kappa_n\det A .
\]
Affine normalization puts $K$ in \emph{John position}, meaning $J(K)=B$.
For a unit vector $v$ define $H_\eta(v)$ for all real $\eta$ and
$C_n(\eta)$ for $\eta\ge0$ by
\[
 H_\eta(v)=\{x:v^\top x\le\eta\},\qquad
 C_n(\eta)=\sup_{\substack{J(K)=B\\ \|v\|=1}}
             \frac{w(K\cap H_\eta(v))}{w(K)} .
\]

Tarasov, Khachiyan and Èrlikh~\cite{tke} introduced the method of
inscribed ellipsoids, in which the decrease of $w$ measures progress.
For central cuts, Khachiyan~\cite{khachiyan} conjectured that the best
uniform factor is $\sqrt e/2$. Zhou, Zou and Liu~\cite{spectral}
proved the conjecture. Zhou~\cite{central} determined $C_n(0)$,
characterized all extremizers and proved stability estimates.

A computed center $\widehat c$ may differ from the John center.
In John position, the bound $\|\widehat c\|\le\varepsilon\le1$ gives
\[
 K\cap\{x:v^\top x\le v^\top\widehat c\}
 \subseteq K\cap H_\varepsilon(v).
\]
Thus $C_n(\varepsilon)$ controls the worst case for a cut through
$\widehat c$. We determine the exact profile on $[0,1]$, resolving
the question posed in \cite[pp.~42--43]{central}.

\Needspace{16\baselineskip}
\begin{thm}[Sharp contraction]\label{main}
For every $n\ge2$ and $0\le\eta\le1$,
\begin{equation}\label{eq:contraction}
C_n(\eta)=L_n(\eta):=
\frac{1+\eta}{2}
\left(\frac{n-\eta}{n-1}\right)^{(n-1)/2}.
\end{equation}
A regular simplex with an outward facet normal $-v$ attains the bound.
In every equality case the new John ellipsoid is $c_\eta+A_\eta B$, where,
with $P=I-vv^\top$,
\begin{equation}\label{eq:optimal-ellipsoid}
c_\eta=\frac{\eta-1}{2}v,\qquad
A_\eta=\frac{1+\eta}{2}vv^{\top}+
\sqrt{\frac{n-\eta}{n-1}}P.
\end{equation}
\end{thm}

For $n=1$ the ratio on $[0,1]$ is $(1+\eta)/2$. In any dimension,
$\eta\ge1$ leaves $B$ feasible and the ratio equals one. Section~7
describes all extremizers for $\eta<1$.

\subsection{Geometry of the bound}

The extreme ellipsoid extends from $-1$ to $\eta$ along $v$.
Its two semiaxis lengths and the resulting volume ratio are
\[
 a_\parallel=\frac{1+\eta}{2},\qquad
 a_\perp=\sqrt{\frac{n-\eta}{n-1}},\qquad
 L_n(\eta)=a_\parallel\,a_\perp^{\,n-1}.
\]
As $\eta$ increases, the axial length grows and the transverse length
decreases. The endpoints give
\[
 C_n(0)=R_n:=\frac12\left(\frac{n}{n-1}\right)^{(n-1)/2},
 \qquad C_n(1)=1.
\]
The sign matters. Section~8.4 shows why substitution of a negative
offset into \eqref{eq:contraction} fails.

\stage{Affine coordinates}
Suppose $J(K)=c_{\rm old}+TB$ with $T$ invertible and
$H=\{x:g^\top x\le\beta\}$ with $g\ne0$. Under $x=c_{\rm old}+Tz$,
\begin{equation}\label{eq:affine-offset}
 v=\frac{T^\top g}{\|T^\top g\|},\qquad
 \eta=\frac{\beta-g^\top c_{\rm old}}{\|T^\top g\|}.
\end{equation}
Both volumes acquire the factor $|\det T|$. In an equality case,
the new ellipsoid in the original coordinates is
$c_{\rm old}+Tc_\eta+TA_\eta B$.

\subsection{Comparison with centroid cuts}\label{sec:centroid}

How does the choice of volume affect the contraction factor?
Let $X$ be uniform on $K$ with mean $m$ and covariance $\Sigma$. For a unit
vector $v$, write
\[
 F_v(h)=\Pr\{v^\top(X-m)\le h\},\qquad
 r_v=\max_{x\in K}v^\top(x-m).
\]
Thus $F_v(h)$ is the fraction of the body retained at signed distance
$h$ from its centroid. Gr\"unbaum's theorem \cite[Section~3]{grunbaum}
gives the sharp bounds
\[
 \left(\frac n{n+1}\right)^n
 \le F_v(0)\le 1-\left(\frac n{n+1}\right)^n .
\]

\Needspace{11\baselineskip}
For $h\ge0$, two natural scales lead to different estimates.
Bertsimas and Vempala \cite[Theorem~3]{bertsimas} use the covariance
scale in their random-walk method. In the coordinates
$\Sigma^{-1/2}(X-m)$ the plane has distance
$h/\sqrt{v^\top\Sigma v}$ from the origin. Apply their estimate to
the opposite halfspace at the point of the plane closest to the origin.
This gives
\[
 F_v(h)\le 1-e^{-1}+\frac{h}{\sqrt{v^\top\Sigma v}} .
\]
Letwin and Yaskin \cite[Theorem~4]{letwin} use the distance $r_v$ to
the supporting plane. With $\xi=-v$ and $\alpha=-h/r_v$ in their
notation, their sharp upper bound reads
\[
 F_v(h)\le 1-
 \left[\frac n{n+1}\left(1-\frac h{r_v}\right)\right]^n,
 \qquad 0\le h<r_v .
\]

For the John ellipsoid the reference point is $c_{\rm old}$, which
can differ from $m$. By \eqref{eq:affine-offset}, a plane with unit
normal $g$ has offset equal to its signed distance from $c_{\rm old}$
divided by the support radius $\|T^\top g\|$ of $J(K)$.

\stage{One cut, two volumes}
For the regular simplex $\Delta$ in Theorem~\ref{main}, the two
centers coincide at the origin and $r_v=n$. The discarded cap
is a copy of $\Delta$ scaled by $(n-\eta)/(n+1)$. For $0\le\eta\le1$
the same cut attains the Letwin--Yaskin bound and \eqref{eq:contraction},
\[
 \begin{aligned}
 \frac{\vol_n(\Delta\cap H_\eta(v))}{\vol_n\Delta}
   &=1-\left(\frac{n-\eta}{n+1}\right)^n,\\
 \frac{w(\Delta\cap H_\eta(v))}{w(\Delta)}
   &=\frac{1+\eta}{2}\left(\frac{n-\eta}{n-1}\right)^{(n-1)/2}.
 \end{aligned}
\]
For the triangle in Figure~\ref{fig:offset} at $\eta=1/2$ the fractions
are $3/4$ and $(3/4)\sqrt{3/2}$, respectively. At $\eta=1$ the cut still
removes a cap of positive volume but leaves the John ellipsoid intact.

\subsection{Proof strategy}

Section~2 constructs an extremizer and reduces the upper bound to
finitely many supporting inequalities $u_i^\top x\le1$.
Let $\alpha_i$ be their multipliers and $\theta$ the multiplier of the
cut. The balance and normalization equations in \cite[(5.45)]{central}
take the form
\[
 \sum_i\alpha_i u_i+\theta v=0,\qquad
 \sum_i\alpha_i+\eta\theta=n .
\]
At $\eta=0$ the old multipliers have fixed total mass $n$.
For $\eta>0$ their mass depends on $\theta$. Section~3 adjusts the
weights and rotates the contact directions together to construct
a matrix $M$ satisfying
\[
 \underbrace{\det A\,\det M\le1}_{\text{support inequalities}},
 \qquad
 \underbrace{\det M\ge L_n(\eta)^{-1}}_{\text{determinant bound}} .
\]
The first inequality holds for every feasible $c+AB$.
Theorem~\ref{det} states the second in normalized form.
For $n\ge4$, Section~5 uses scalar interpolation. The error is
controlled by an integral whose integrand decreases with the offset.
We prove this pointwise by separating the left endpoint value from
a ratio of kernels. Section~6 controls the mixed matrix entries
directly for $n=2,3$.
Sections~7 and~8 give the equality cases and the consequences for
approximate centers.

\Needspace{14\baselineskip}
\section{John frames and the finite primal problem}

By John's theorem \cite{gg,john}, a body containing $B$ is in John
position precisely when it has a finite set of supporting directions
$u_i\in S^{n-1}$ and weights $\lambda_i>0$ satisfying
\begin{equation}\label{eq:john-frame}
u_i^{\top}x\le1\quad(x\in K),\qquad
\sum_i\lambda_i u_i=0,\qquad
\sum_i\lambda_i u_i u_i^{\top}=I.
\end{equation}
We call these data a \emph{supporting John frame} $\mathcal U$. Taking
traces gives $\sum_i\lambda_i=n$. The contact polytope satisfies
\[
 B\subseteq K\subseteq P_{\mathcal U}
 :=\bigcap_i\{x:u_i^\top x\le1\},\qquad J(P_{\mathcal U})=B .
\]
Indeed a recession direction $z$ would satisfy
\[
 u_i^\top z\le0\ \ (\forall i)
 \ \Longrightarrow\ u_i^\top z=0\ \ (\forall i)
 \ \Longrightarrow\ \|z\|^2=\sum_i\lambda_i(u_i^\top z)^2=0.
\]
The first implication uses the zero first moment. Thus the polytope
is bounded and the same frame certifies its John ellipsoid. Taking the
supremum over contact polytopes therefore preserves $C_n(\eta)$.

\stage{The finite problem}
The support of $c+AB$ in direction $g$ is $g^\top c+\|Ag\|$.
For $P_{\mathcal U}\cap H_\eta(v)$ the standard formulation
\cite[Section~8.4.2]{boyd} gives
\begin{equation}\label{eq:primal}
\begin{aligned}
\operatorname{maximize}_{A=A^{\top}\succ0,\ c}\quad&\log\det A,\\
\text{subject to}\quad
&u_i^{\top}c+\|Au_i\|\le1,\\
&v^{\top}c+\|Av\|\le\eta.
\end{aligned}
\end{equation}
Each row is a second-order cone constraint. The last uses the full
norm $\|Av\|$ since $v$ need not be an eigenvector. For a general
$K$, every ellipsoid in $K\cap H_\eta(v)$ is feasible for this
problem, which suffices for the upper bound.

\subsection{The equality construction}

Put $b=1/n$. Choose any supporting John frame $(w_j,\mu_j)$
in $v^\perp$, so $\sum_j\mu_jw_j=0$ and
$\sum_j\mu_jw_jw_j^\top=P$. Lift it to a pole and a latitude,
\begin{equation}\label{eq:latitude-frame}
 \begin{aligned}
 u_0&=-v,                         & \lambda_0&=\frac1{1+b},\\
 u_j&=bv+\sqrt{1-b^2}\,w_j,        & \lambda_j&=\frac{\mu_j}{1-b^2}.
 \end{aligned}
\end{equation}
With $\Lambda=\sum_{j\ge1}\lambda_j=1/[b(1+b)]$, the axial moments are
\[
 -\lambda_0+b\Lambda=0,\qquad \lambda_0+b^2\Lambda=1.
\]
The transverse moments give $P$ and the mixed moments vanish.

\begin{figure}[htbp]
\centering
\begin{tikzpicture}[x=1.45cm,y=1.45cm,font=\small, line join=round]
\foreach \shift/\h/\captext in {0/0/{0},5.05/0.5/{1/2}}{
 \begin{scope}[shift={(\shift,0)}]
  \pgfmathsetmacro{\aax}{sqrt(2-\h)}
  \pgfmathsetmacro{\aay}{(1+\h)/2}
  \pgfmathsetmacro{\cy}{(\h-1)/2}
  \pgfmathsetmacro{\cx}{(2-\h)/sqrt(3)}
  \fill[black!5] (-1.73205,-1)--(1.73205,-1)--(\cx,\h)--(-\cx,\h)--cycle;
  \fill[ink!13] (0,\cy) ellipse [x radius=\aax,y radius=\aay];
  \draw[black!64,thick] (-1.73205,-1)--(1.73205,-1)--(0,2)--cycle;
  \draw[black!62,densely dashed,semithick] (0,0) circle[radius=1];
  \draw[ink,very thick] (0,\cy) ellipse[x radius=\aax,y radius=\aay];
  \draw[accent,thick] (-1.83,\h)--(1.83,\h);
  \fill[ink] (0,\cy) circle[radius=1.4pt] node[right=1pt] {$c_\eta$};
  \fill[black] (0,0) circle[radius=1.2pt] node[above left=0pt] {$0$};
  \node at (0,-1.30) {$\eta=\captext$};
 \end{scope}
}
\end{tikzpicture}
\caption{An extremizing triangle for two offsets. The dashed circle is the original
John ellipse. The shaded ellipse touches the horizontal cut and all three sides.
As the cut moves upwards the vertical semiaxis grows and the horizontal one shrinks.}
\label{fig:offset}
\end{figure}
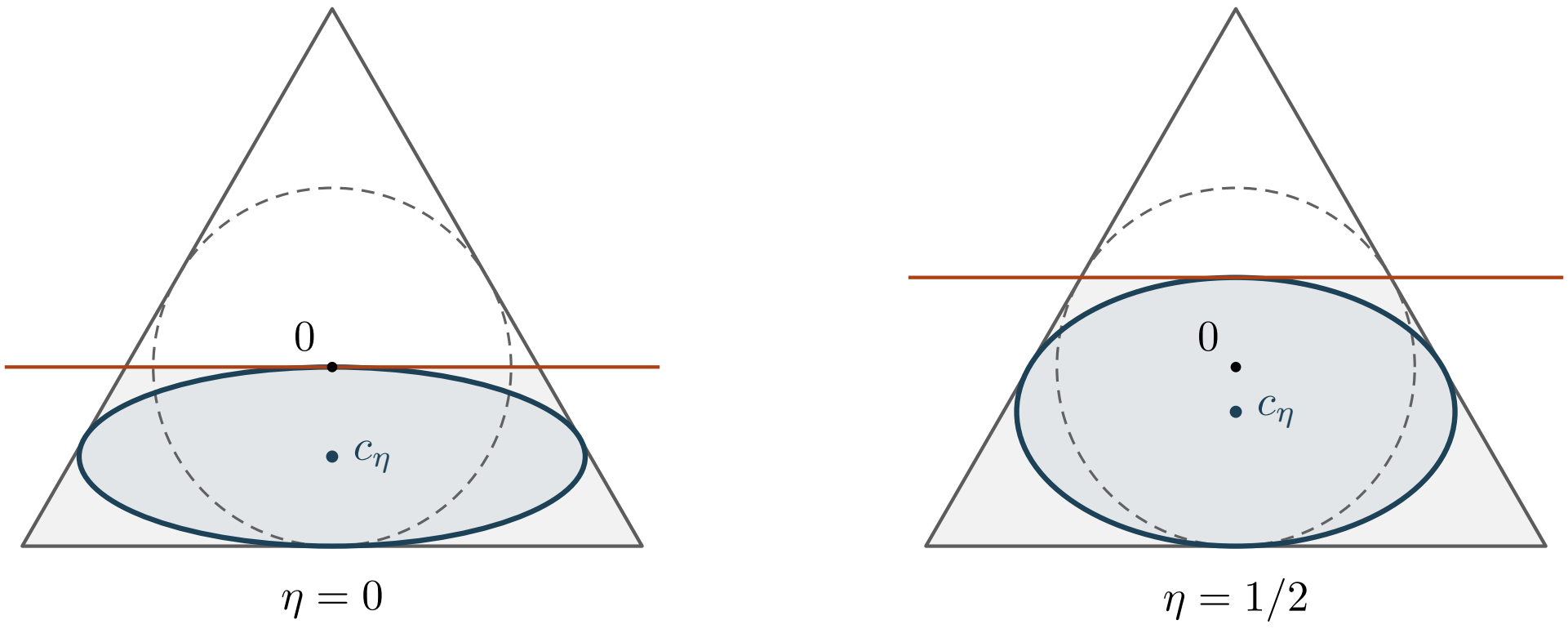

The ellipsoid \eqref{eq:optimal-ellipsoid} touches the pole and the cut.
At each latitude direction $u^\top v=b$ its support is
\begin{equation}\label{eq:latitude-support}
\frac{b(\eta-1)}2+
\sqrt{\frac{b^2(1+\eta)^2}{4}
      +\frac{(1-b\eta)(1-b^2)}{1-b}}
=1.
\end{equation}
Thus the model ellipsoid lies in $P_{\mathcal U}\cap H_\eta(v)$
for the lifted frame, proving $C_n(\eta)\ge\det A_\eta=L_n(\eta)$.
For a regular transverse simplex the lifted normals have pairwise
inner products $-1/n$, giving a regular $n$-simplex.
Figure~\ref{fig:offset} shows
how the oblique supports determine the transverse radius.

\section{A dual certificate for the cut ellipsoid}

For rows $g_r^\top x\le\beta_r$ seek multipliers $\alpha_r\ge0$
and vectors $q_r$ satisfying
\begin{equation}\label{eq:dual-conditions}
 \begin{aligned}
 \|q_r\|&\le\alpha_r,& M&:=\sum_rq_rg_r^\top=M^\top\succ0,\\
 \sum_r\alpha_rg_r&=0,& \sum_r\alpha_r\beta_r&=n .
 \end{aligned}
\end{equation}
For any feasible $(c,A)$ the support inequalities give
\[
\operatorname{tr}(AM)
=\sum_rq_r^{\top}Ag_r
\le\sum_r\alpha_r\|Ag_r\|
\le\sum_r\alpha_r(\beta_r-g_r^{\top}c)=n.
\]
Apply the arithmetic--geometric mean inequality to the eigenvalues
of $A^{1/2}MA^{1/2}$ to obtain
\begin{equation}\label{eq:dual-bound}
\det A\,\det M
\le\left(\frac{\operatorname{tr}(AM)}n\right)^n\le1.
\end{equation}
It suffices to construct one such $M$ with $\det M\ge L_n(\eta)^{-1}$.
This implication uses only weak duality.

\subsection{Parameters and admissibility}

For $0\le\eta<1$, resolve each contact into its height and transverse part,
\[
 s_i=u_i^\top v,\qquad y_i=Pu_i,\qquad u_i=s_i v+y_i.
\]
The multiplier of the cut changes the balance only along $v$.
We choose weights affine in $s_i$ and require the matrix for the
frame \eqref{eq:latitude-frame} to equal $A_\eta^{-1}$. With $b=1/n$ use
\begin{equation}\label{eq:parameters}
 \begin{aligned}
 \theta&=\frac{(1+b)(1-\eta)}{2(1+\eta)(1-b\eta)},&
 c_0&=1-b\eta\theta,& t&=\theta/c_0,\\
 a&=\frac{b(1-\eta)}{2-b(1+\eta)},&
 \rho&=\sqrt{1-a^2},& f(s)&=\frac{1-ts}{1-as}.
 \end{aligned}
\end{equation}
Here $c_0$ is a scalar normalization. Put
\[
 d=2-b(1+\eta),\qquad N=2+(2-3b-b^2)\eta-b(1-b)\eta^2 .
\]
Since $0<b\le1/2$, concavity in $\eta$ gives
$N\ge\min\{2,4(1-b)\}=2$. Also $a\le b/(2-b)$ by cross multiplication.
In particular,
\[
 \begin{aligned}
 c_0&=\frac{N}{2(1+\eta)(1-b\eta)}>0,&
 t&=\frac{(1+b)(1-\eta)}{N}\le\frac{1+b}{2},\\
 t-a&=\frac{(1-\eta)(1-b)(1-b\eta)(2+b-b\eta)}{dN}>0,&
 0&<a\le1/3 .
 \end{aligned}
\]
Thus $a<t<1$ and $f>0$ on $[-1,1]$.

\stage{Weights and directions}
For the old rows and the cut, set
\begin{equation}\label{eq:dual-directions}
p_i=\frac{(s_i-a)v+\rho y_i}{1-as_i},\qquad
\alpha_i=c_0\lambda_i(1-ts_i),\qquad \alpha_c=\theta.
\end{equation}
The identity $(s-a)^2+\rho^2(1-s^2)=(1-as)^2$ gives $\|p_i\|=1$.
The choice of $a$ aligns these directions with the model on both
contact levels. At the pole $p_i=-v$, and at $s_i=b$ the identity
$(b-a)/\rho=b\,a_\parallel/a_\perp$ gives
$p_i=A_\eta u_i/\|A_\eta u_i\|$.
For an arbitrary frame the two John moments yield
\[
\sum_i\alpha_i u_i+\theta v=0,\qquad
\sum_i\alpha_i+\eta\theta=c_0n+\eta\theta=n.
\]

\subsection{Factorization and the common rotation}

Define
\begin{equation}\label{eq:certificate-factors}
T=\sum_i\lambda_i f(s_i)u_i u_i^{\top},\qquad
F=T+\frac{t}{1-a}vv^{\top},\qquad
D=\rho P+\rho^2vv^{\top}.
\end{equation}
Since $(1-as)f(s)=1-ts$, the moments in \eqref{eq:john-frame} imply
\[
 \sum_i\lambda_i f(s_i)u_i=aTv-tv.
\]
Expanding the sum of outer products gives
\[
 \begin{aligned}
 Q&:=\sum_i\alpha_i u_ip_i^\top+\theta vv^\top\\
  &=c_0\bigl[T(\rho P+vv^\top)-a(aTv-tv)v^\top+t vv^\top\bigr]\\
  &=c_0FD .
 \end{aligned}
\]
Both $F$ and $D$ are positive definite. The left polar decomposition
of $Q$ supplies the same orthogonal transformation for every row,
\[
 Q=MO,\qquad M=(QQ^\top)^{1/2},\qquad O=M^{-1}Q .
\]
Taking $q_i=\alpha_i Op_i$ and $q_c=\theta Ov$ preserves the norms and gives
\[
 \sum_iq_i u_i^\top+q_cv^\top=OQ^\top=M .
\]
This proves feasibility in \eqref{eq:dual-conditions}. Since $\det Q>0$,
\begin{equation}\label{eq:polar-determinant}
\det M=\det Q=c_0^n\rho^{n+1}\det F.
\end{equation}

\section{The determinant inequality for a John frame}

For the frame \eqref{eq:latitude-frame} the model matrix $F_0$ is independent of
the transverse frame. In the splitting $\R v\oplus v^\perp$ it has the form
\begin{equation}\label{eq:model-eigenvalues}
 \begin{aligned}
 F_0&=A_0 vv^\top+B_0P,\\
 A_0&=\frac{f(-1)+bf(b)}{1+b}+\frac{t}{1-a}
      =\frac{d^2}{(1-b)N},\\
 B_0&=f(b)=\frac{(1+\eta)d}{N}.
 \end{aligned}
\end{equation}
The two eigenvalues of $c_0F_0D$ are
\[
 c_0A_0\rho^2=\frac{2}{1+\eta},\qquad
 c_0B_0\rho=\sqrt{\frac{1-b}{1-b\eta}} .
\]
Consequently
\begin{equation}\label{eq:model-inverse}
c_0F_0D=A_\eta^{-1}.
\end{equation}

\begin{thm}[Determinant bound]\label{det}
For every supporting John frame, $n\ge2$ and $0\le\eta<1$,
\begin{equation}\label{eq:normalized-determinant}
 \widehat F:=F_0^{-1/2}FF_0^{-1/2},\qquad \det\widehat F\ge1 .
\end{equation}
Equality holds exactly when $s_i\in\{-1,b\}$ for every positive-weight
contact. Equivalently,
\[
\det Q\ge L_n(\eta)^{-1}
=\frac{2}{1+\eta}
\left(\frac{1-b}{1-b\eta}\right)^{(n-1)/2}.
\]
\end{thm}

\begin{proof}[Proof of Theorem~\ref{main} assuming Theorem~\ref{det}]
By \eqref{eq:dual-bound}, \eqref{eq:polar-determinant} and \eqref{eq:model-inverse},
\[
 \det A\le\frac1{\det M}
 =\frac{L_n(\eta)}{\det\widehat F}\le L_n(\eta).
\]
Section~2.1 gives the reverse bound for the supremum. Section~7
identifies the ellipsoid in every equality case. In dimension one
$K=[-1,1]$. For $\eta\ge1$, the inclusions
$B\subseteq K\cap H_\eta(v)\subseteq K$ give equality.
\end{proof}

\section{The determinant bound in dimensions four and higher}

Fix $n\ge4$ and $0\le\eta<1$. We reduce the matrix inequality to a
comparison of measures on $[-1,1]$. The contact heights determine
\[
 \mu=\sum_i\lambda_i\delta_{s_i},\qquad
 \mu_*=\frac{\delta_{-1}}{1+b}+\frac{\delta_b}{b(1+b)}.
\]
The second measure comes from \eqref{eq:latitude-frame}. By \eqref{eq:john-frame},
\begin{equation}\label{eq:height-moments}
 \int(1,s,s^2)\,d\mu=\int(1,s,s^2)\,d\mu_*=(n,0,1).
\end{equation}
The first step retains all transverse and mixed entries of $T$.
Only after bounding their contribution do we use these scalar moments.

\subsection{Compression in one additional dimension}

Keep \eqref{eq:parameters} and \eqref{eq:certificate-factors}. Set
$\gamma=t/(1-a)$, so $F=T+\gamma vv^\top$. Augment the contacts by
one coordinate,
\[
 \widehat u_i=\binom{u_i}{\sqrt b},\qquad
 V_i=\sqrt{\lambda_i}\,\widehat u_i,\qquad V=[V_1\ \cdots\ V_m].
\]
The frame identities give $VV^\top=I_{n+1}$ and
$\|V_i\|^2=(1+b)\lambda_i$. Define
\[
 X=\sum_i f(s_i)V_iV_i^\top\succ0 .
\]
For $|S|=n+1$ put $w_S=(\det V_S)^2$. The Cauchy--Binet formula yields
\[
 \sum_S w_S=1,\qquad
 \det X=\sum_S w_S\prod_{i\in S} f(s_i).
\]
To find the weight of a fixed column compare coefficients of $z$ in
\[
 \sum_S w_S(1+z\Id_{\{i\in S\}})
 =\det(I+zV_iV_i^\top)=1+z\|V_i\|^2 .
\]
Concavity of the logarithm now gives
\begin{equation}\label{eq:compressed-bound}
 \log\det X
 \ge \sum_S w_S\sum_{i\in S}\log f(s_i)
 =(1+b)\int\log f\,d\mu .
\end{equation}

\subsection{Eliminating the inverse axial moment}

The two axial moments are $z=v^\top Tv$ and $q=v^\top T^{-1}v$.
Using $(1-as)f(s)=1-ts$ twice gives
\[
 \sum_i\lambda_i f(s_i)u_i=aTv-tv,\qquad
 \sum_i\lambda_i f(s_i)=n-at+a^2 z .
\]
Hence the upper left block of $X$ is $T$ and
\[
X=
\begin{pmatrix}
T&\sqrt b(aTv-tv)\\
\sqrt b(aTv-tv)^\top&1-bat+ba^2z
\end{pmatrix}.
\]
The Schur complement and the determinant lemma give, respectively,
\[
 \begin{aligned}
 \det X/\det T
 &=1-bat+ba^2z-b(aTv-tv)^\top T^{-1}(aTv-tv)\\
 &=1+bat-bt^2q>0,\\
 \det F/\det T&=1+\gamma q .
 \end{aligned}
\]
Put $k_0=1+bat$. The ratio below increases in $q$ on its domain.
Cauchy--Schwarz gives $q\ge1/z$, so
$k_0-bt^2/z\ge k_0-bt^2q>0$. Hence
\begin{equation}\label{eq:determinant-ratio}
 \frac{\det F}{\det X}
 =\frac{1+\gamma q}{k_0-bt^2q}
 \ge\frac{z+\gamma}{k_0z-bt^2}.
\end{equation}
Combining \eqref{eq:compressed-bound} and \eqref{eq:determinant-ratio} yields
\begin{equation}\label{eq:scalar-bound}
 \log\det F\ge(1+b)\int\log f\,d\mu+\phi(z),\qquad
 \phi(z)=\log\frac{z+\gamma}{k_0z-bt^2}.
\end{equation}

\stage{The tangent at the model measure}
We have
\begin{equation}\label{eq:axial-moments}
 z=\int s^2f(s)\,d\mu,\qquad
 z_*=\int s^2f(s)\,d\mu_*=\frac{f(-1)+bf(b)}{1+b}.
\end{equation}
Since $k_0/(k_0z-bt^2)>1/(z+\gamma)>0$,
\[
 \phi'(z)=\frac1{z+\gamma}-\frac{k_0}{k_0z-bt^2}<0,\qquad
 \phi''(z)=\frac{k_0^2}{(k_0z-bt^2)^2}-\frac1{(z+\gamma)^2}>0 .
\]
Define
\begin{equation}\label{eq:tangent-function}
p=\phi'(z_*)<0,\qquad
g(s)=(1+b)\log f(s)+p\,s^2f(s).
\end{equation}
The tangent inequality for $\phi$ in \eqref{eq:scalar-bound} becomes
\begin{equation}\label{eq:tangent-bound}
 \log\det F\ge\int g\,d\mu+\phi(z_*)-pz_* .
\end{equation}

For the model frame $T_*=z_*vv^\top+f(b)P$, so $q_*=1/z_*$.
The augmented pole column has norm one and is orthogonal to the
augmented latitude vectors.
Thus $X_*$ acts by $f(-1)$ on the pole and by $f(b)$ on its orthogonal
complement, giving
\[
 \log\det X_*=\log f(-1)+n\log f(b)=(1+b)\int\log f\,d\mu_*.
\]
Every bound through \eqref{eq:tangent-bound} is exact for $F_*=F_0$. It remains
to prove the scalar comparison
\[
 \int g\,d\mu\ge\int g\,d\mu_*
 =\frac{g(-1)}{1+b}+\frac{g(b)}{b(1+b)} .
\]

\subsection{A quadratic minorant with an exact remainder}

Let $\mathcal H$ denote quadratic Hermite interpolation at $-1,b,b$,
and $h=\mathcal H g$. Thus
\[
 h(-1)=g(-1),\qquad h(b)=g(b),\qquad h'(b)=g'(b).
\]
The moments \eqref{eq:height-moments} give
\begin{equation}\label{eq:interpolant-moments}
 \int h\,d\mu=\int h\,d\mu_*=\int g\,d\mu_* .
\end{equation}
It suffices to show $g\ge h$ on $[-1,1]$ with strict inequality off
the two interpolation nodes.

\stage{The common factor}
Write $D_b(s)=(1+s)(s-b)^2$ and
$K_r(s)=[(1+r)(1-br)^2(1-rs)]^{-1}$. In each identity below, multiplying the error by the linear
denominator gives a polynomial of degree at most three divisible by
$D_b$. Evaluating that polynomial at the zero of the denominator
fixes the constant factor. This gives
\[
 \begin{aligned}
 (I-\mathcal H)\left(\frac{s}{1-rs}\right)
    &=r^2 D_b(s)K_r(s),\\
 (I-\mathcal H)\left(\frac{s^3}{1-as}\right)
    &=D_b(s)K_a(s).
 \end{aligned}
\]
The two parts of $g$ use exactly these kernels,
\[
 \log f(s)=-\int_a^t\frac{s}{1-rs}\,dr,\qquad
 s^2f(s)=s^2-(t-a)\frac{s^3}{1-as}.
\]
Interpolation commutes with integration since the node values and the
derivative at $b$ are continuous in $r$. It reproduces $s^2$, so
\begin{equation}\label{eq:interpolation-error}
 g(s)-h(s)=D_b(s)\left[
 (-p)(t-a)K_a(s)-(1+b)\int_a^t r^2 K_r(s)\,dr\right].
\end{equation}

\stage{A uniform bound}
For $a\le r\le t$ and $-1\le s\le1$,
\[
\frac{1-a}{1-r}-\frac{1-as}{1-rs}
=\frac{(r-a)(1-s)}{(1-r)(1-rs)}\ge0.
\]
The ratio of the integral term in \eqref{eq:interpolation-error} to the positive first
term is therefore at most
\begin{equation}\label{eq:error-ratio}
 \mathcal R(b,\eta)=
 \frac{(1+b)(1-a^2)(1-ab)^2}{(-p)(t-a)}
 \int_a^t \frac{r^2\,dr}{(1-r^2)(1-br)^2}.
\end{equation}
We have obtained
\begin{equation}\label{eq:minorant-bound}
 g(s)-h(s)\ge(-p)(t-a)K_a(s)D_b(s)\,[1-\mathcal R(b,\eta)] .
\end{equation}
It remains to check a strict inequality in two parameters.

\subsection{Monotonicity in the offset and the central endpoint}

We prove successively that
\[
 \mathcal R(b,\eta)\le\mathcal R(b,0)\le\mathcal R(1/4,0)<1
 \qquad(0<b\le1/4).
\]

\stage{Varying the offset}
We first put the integral on a fixed interval. Write
\[
 G(y)=\frac{y^2}{(1-y^2)(1-by)^2},\qquad
 S=3+\eta+b(1-\eta),\qquad
 \mathcal N=N(1+bt)=N+b(1+b)(1-\eta).
\]
To track the normalization, use $z_*+\gamma=A_0$ and
\[
 k_0z_*-bt^2=\frac{(1+t)f(b)}{1+a}
            =\frac{(1+\eta)d^2S}{2N^2},\qquad
 k_0\gamma+bt^2=\frac{t(1+bt)}{1-a}.
\]
Thus by \eqref{eq:tangent-function} and \eqref{eq:model-eigenvalues},
\[
 -p=\frac{k_0\gamma+bt^2}{(z_*+\gamma)(k_0z_*-bt^2)}
    =\frac{(1+b)(1-\eta)N\mathcal N}{(1+\eta)d^3 S}.
\]
Substituting in \eqref{eq:error-ratio}, with
$1-ab=(1-b)[2+b(1-\eta)]/d$ and $1-a^2=4(1-b)(1-b\eta)/d^2$, gives
\begin{equation}\label{eq:reduced-integral}
 \mathcal R(b,\eta)=
 \frac{4(1-b)^2(1+\eta)[2+b(1-\eta)]S}{(1-\eta)^2\mathcal N}
 \int_a^t G(r)\,dr .
\end{equation}
Put $r=(1-x)a+xt$. The factor $t-a$ from $dr$ cancels the one
in \eqref{eq:error-ratio}. Hence $\mathcal R(b,\eta)=\int_0^1J(b,\eta,x)\,dx$, where
\begin{equation}\label{eq:integrand}
 \begin{aligned}
 J(b,\eta,x)&=\frac{(1+b)(1-a^2)(1-ab)^2}{-p}\,G(r)
              =J_0\,\frac{G(r)}{G(a)},\\
 J_0&=J(b,\eta,0)=\frac{(1+b)a^2}{-p}
      =\frac{b^2(1-\eta^2)dS}{N\mathcal N}.
 \end{aligned}
\end{equation}

\begin{lem}[Offset monotonicity]\label{lem:offset}
Treat $b$ in \eqref{eq:integrand} as a real parameter.
For $0<b\le1/2$, $0\le\eta<1$ and $0\le x\le1$,
\begin{equation}\label{eq:derivative-sign}
 -\partial_\eta J(b,\eta,x)
 \ge \left(\frac1{24}+\frac{\eta}{2}\right)J(b,\eta,x)>0 .
\end{equation}
At $\eta=0$ the derivative is taken from the right.
\end{lem}

\begin{proof}
We separate the motion of $r$ relative to $a$ from the change of
the left endpoint value $J_0$. Write primes for $\eta$-derivatives and set
\[
 \alpha=-\frac{a'}a=\frac{2(1-b)}{(1-\eta)d},\qquad
 \beta=-\bigl(\log(t/a)\bigr)'=\frac{N'}N+\frac bd
       =\frac{(1-b)[d^2+2b(1-b)]}{dN}.
\]
Both rates are positive. Since $-r'/r=\alpha+(xt/r)\beta$, the
logarithmic derivative of \eqref{eq:integrand} gives the decomposition
\begin{equation}\label{eq:positive-decomposition}
 -\frac{\partial_\eta J}{J}
 =D_0+\alpha\bigl[H(r)-H(a)\bigr]+\frac{xt}{r}\,\beta H(r),
 \qquad D_0=-\frac{J_0'}{J_0},
\end{equation}
where
\[
 \begin{aligned}
 H(y)&=\frac{yG'(y)}{G(y)}
      =\frac{2}{1-y^2}+\frac{2by}{1-by},\\
 H(r)-H(a)&=2(r-a)\left[
 \frac{r+a}{(1-r^2)(1-a^2)}+\frac{b}{(1-br)(1-ba)}\right].
 \end{aligned}
\]
Here $G'$ denotes the derivative in its argument. Since $0<a\le r\le t<1$,
the last two terms of \eqref{eq:positive-decomposition} are nonnegative.

It remains to bound $D_0$. Put
\[
 k=b(1-b),\qquad U=2-3b-b^2,\qquad V=U-b(1+b).
\]
Then $N=2+U\eta-k\eta^2$, $\mathcal N'=V-2k\eta$ and
\[
 D_0=\frac{2\eta}{1-\eta^2}+\frac bd-\frac{1-b}{S}
     +\frac{U-2k\eta}{N}+\frac{V-2k\eta}{\mathcal N}.
\]
Write $b/d=b/(2-b)+\eta b^2/[(2-b)d]$ and
$U/N=U/2-\eta U(U-k\eta)/(2N)$. Grouping terms with
$V+b=(1-2b)(2+b)$ and $1-4k=(1-2b)^2$ gives
\[
 \begin{aligned}
 D_0={}&\mathcal B(b)+\frac{(1-b)(S-3)}{3S}
      +\frac{(1-2b)(2+b)+b(\mathcal N-2)/2}{\mathcal N}+\eta\,\Xi,\\
 \mathcal B(b)={}&\frac{U}{2}+\frac{b}{2-b}-\frac{1-b}{3}-\frac b2
       =\frac1{24}+\frac{(1-2b)(3-2b)(10+3b)}{24(2-b)},\\
 \Xi={}&\frac{2}{1-\eta^2}+\frac{b^2}{(2-b)d}
      -2k\left(\frac1N+\frac1{\mathcal N}\right)
      -\frac{U(U-k\eta)}{2N}\\
   ={}&\frac12+\frac{2\eta^2}{1-\eta^2}+\frac{b^2}{(2-b)d}
      +\frac{(1-2b)^2}{2}\\
    &+k\left(\frac{N-2}{N}+\frac{\mathcal N-2}{\mathcal N}\right)
      +\frac{2(N-2)+(2-U)(2+U)+Uk\eta}{2N}.
 \end{aligned}
\]
Since $S\ge3$, $\mathcal N\ge N\ge2$, $k>0$ and $0<U\le2$,
we have $\Xi\ge1/2$ and $D_0\ge1/24+\eta/2$.
This proves \eqref{eq:derivative-sign}.
\end{proof}

Integrate \eqref{eq:derivative-sign} after division by $J$ at fixed $x$,
then integrate the resulting pointwise bound in $x$. We obtain
\begin{equation}\label{eq:offset-monotonicity}
 \mathcal R(b,\eta)\le e^{-\eta/24-\eta^2/4}\mathcal R(b,0)
 \le\mathcal R(b,0)
 \qquad (0<b\le1/2,\ 0\le\eta<1).
\end{equation}
Only $b\le1/4$ will be used below. The case $\eta=1$ was settled
by inclusion in Section~4 and requires no division by $t-a$.

\stage{Varying the dimension}
At $\eta=0$, $a=b/(2-b)$ and $t=(1+b)/2$. Put $w=(r-a)/(1-ar)$.
Then $dr/(1-r^2)=dw/(1-w^2)$ and $(1-b)r/(1-br)=\psi_b(w)$,
so \eqref{eq:reduced-integral} becomes
\begin{equation}\label{eq:central-integral}
\mathcal R(b,0)
=\pi(b)\int_0^{\ell_b}
\frac{\psi_b(w)^2}{1-w^2}\,dw,
\end{equation}
where
\[
\pi(b)=\frac{4(2+b)(3+b)}{b^2+b+2},\qquad
\psi_b(w)=\frac{2w+b(1-w)}{2+b(1-w)},\qquad
\ell_b=\frac{2+b}{4+b}.
\]
For $0\le b\le1/4$ and $0\le w\le9/17$, differentiation gives
\[
 \begin{aligned}
 \pi'(b)&=\frac{16(1-2b-b^2)}{(b^2+b+2)^2}>0,\\
 \partial_b\psi_b(w)&=\frac{2(1-w)^2}{[2+b(1-w)]^2}\ge0,\qquad
 \ell_b'=\frac{2}{(4+b)^2}>0 .
 \end{aligned}
\]
Since $\psi_b\ge0$ and $\ell_{1/4}=9/17$, we have
\begin{equation}\label{eq:dimension-monotonicity}
\mathcal R(b,0)\le\mathcal R(1/4,0)
\qquad(0<b\le1/4).
\end{equation}

\stage{The endpoint integral}
At the endpoint, \eqref{eq:central-integral} reads
\[
\mathcal R(1/4,0)=\frac{468}{37}
\int_0^{9/17}\frac{(1+7w)^2}{(1-w^2)(9-w)^2}\,dw.
\]
The exact partial-fraction identity
\[
\frac{(1+7w)^2}{(1-w^2)(9-w)^2}
=\frac{9}{50(1+w)}+\frac1{2(1-w)}
-\frac8{25(9-w)}-\frac{256}{5(9-w)^2}
\]
therefore gives
\begin{equation}\label{eq:endpoint-value}
\mathcal R(1/4,0)
=\frac{2106\log13-468\log2-4160}{925}
<\frac{124}{125}<1.
\end{equation}
For a short rational check use $\log13=4\log2-\log(16/13)$.
For $0<q<1$ put $T_m(q)=2\sum_{j=0}^{m-1}q^{2j+1}/(2j+1)$.
The geometric bound on the tail gives
\[
 0<\log\frac{1+q}{1-q}-T_m(q)
 <\frac{2q^{2m+1}}{(2m+1)(1-q^2)}.
\]
Taking $q=1/3$ and $3/29$, respectively, yields
\[
 \log2<\frac{23581}{34020}<\frac{69316}{10^5}
 \quad(m=3),\qquad
 \log(16/13)>\frac{5064}{24389}>\frac{20760}{10^5}
 \quad(m=2).
\]
Thus $7956\log2-2106\log(16/13)-4160<91757536/10^5
<925\cdot124/125$.
Together \eqref{eq:offset-monotonicity}, \eqref{eq:dimension-monotonicity} and \eqref{eq:endpoint-value}
give $\mathcal R(1/n,\eta)<1$ for $n\ge4$.

\subsection{Equality in the determinant bound}

By \eqref{eq:tangent-bound}, \eqref{eq:interpolant-moments} and \eqref{eq:minorant-bound},
\[
 \log\det\widehat F\ge\int (g-h)\,d\mu
 \ge(-p)(t-a)[1-\mathcal R(b,\eta)]
        \int K_a(s)D_b(s)\,d\mu(s)\ge0.
\]
The prefactor is strictly positive. Equality requires every contact
height to lie in $\{-1,b\}$. Conversely, for these heights the John
moments give $T=T_*$ and $F=F_0$. This proves Theorem~\ref{det}
for $n\ge4$.

\section{The determinant bound in dimensions two and three}

The mixed block can be controlled directly when $\dim v^\perp\le2$.
Retain \eqref{eq:parameters} and \eqref{eq:model-eigenvalues}, write $e=\eta<1$, and put
\[
 \nu_i=\frac{\lambda_i}{1-as_i},\qquad
 \chi=\sum_i\nu_i(1+s_i)(s_i-b)^2 .
\]
The factor from the Hermite remainder reappears here. In particular,
$\chi=0$ exactly when all heights belong to $\{-1,b\}$.

\subsection{The normalized blocks}

In $\R v\oplus v^\perp$ write
\[
 \widehat F=\begin{pmatrix}1-x&j^\top\\j&I+E\end{pmatrix},\qquad
 \sigma=\tr E,\qquad g=\frac{t-a}{1-tb}.
\]
The required moment identities follow by inserting $1-as_i$
into \eqref{eq:john-frame}. With sums over $i$ they read
\[
 \begin{aligned}
 N_k&=\sum_i\nu_i s_i^k,&
 (N_k-aN_{k+1})_{k=0}^2&=(n,0,1),\\
 C_k&=\sum_i\nu_i s_i^k y_i,& C_0&=aC_1=a^2C_2,\\
 Y_k&=\sum_i\nu_i s_i^k y_i y_i^\top,& Y_0-aY_1&=I.
 \end{aligned}
\]
Subtract the model entries using
$f(s)/f(b)-1=-g(s-b)/(1-as)$. This gives
\[
 E=-g(Y_1-bY_0),\qquad
 j=-\frac{t-a}{\sqrt{A_0B_0}}C_2.
\]
For the axial entry, $v^\top Tv=N_2-tN_3=1-(t-a)N_3$.
To compute both the axial change and the trace, substitute
$N_2=1+aN_3$, $N_1=aN_2$ and $N_0=n+aN_1$. This gives
\[
 \begin{aligned}
 \chi&=(1-ab)\bigl[1-b-ab+(1+a)(1-ab)N_3\bigr]\\
     &=(1+a)(1-ab)^2(N_3-N_{3,*}),\\
 \sigma/g&=N_3-N_1+b(N_0-N_2)=\frac{1-a}{1-ab}\,\chi .
 \end{aligned}
\]
Here the star denotes the model frame, for which $\chi=0$, and the
trace formula uses $\|y_i\|^2=1-s_i^2$. Thus
\begin{equation}\label{block-ratio}
 \begin{aligned}
 x&=\frac{(t-a)\chi}{(1+a)(1-ab)^2 A_0},&
 \sigma&=\frac{(t-a)(1-a)\chi}{(1-ab)(1-tb)},\\
 x&=r\sigma,& r&=\frac{(1+e)[2-b(1+e)]}{4(1-be)} .
 \end{aligned}
\end{equation}

\subsection{Gram and spectral constraints}

The two spectral bounds are
\[
 \begin{aligned}
 \ell&=\frac{(t-a)(1-b)}{(1-a)(1-tb)}
     =\frac{(1-e)(1-be)}{2(1+e)},\\
 \tau&=\frac{(t-a)(1+b)}{(1+a)(1-tb)}
     =\frac{(1+b)(1-e)}{2(1+e)}.
 \end{aligned}
\]
Define
\[
 r_i=\sqrt{\frac{t-a}{1+a}}
 \binom{(s_i-b)/[(1-ab)\sqrt{A_0}]}{y_i/\sqrt{B_0}} .
\]
For the mixed entry,
$\sum_i\nu_i(1+s_i)(s_i-b)y_i=(1+a)(1-ab)C_2$.
Using this and the formulas for $E,x$ gives
\begin{equation}\label{gram}
 \begin{pmatrix}x&-j^\top\\-j&\tau I-E\end{pmatrix}
   =\sum_i\nu_i(1+s_i)r_ir_i^\top\succeq0 .
\end{equation}
To see both spectral bounds, set $c_*=(1-b)/(1-ab)$. Then
\[
 \begin{aligned}
 \sum_i\nu_i(1-s_i)y_i y_i^\top
   &=c_*(I+E/\ell),\\
 \sum_i\nu_i(1+s_i)y_i y_i^\top
   &=\frac{(1+a)(1-tb)}{(t-a)(1-ab)}(\tau I-E).
 \end{aligned}
\]
Only nonpolar contacts contribute to the transverse second moment
$I$. They span $v^\perp$ and have $1\pm s_i>0$, so both sums are
positive definite. For the trace, use the complementary polynomial
\[
 \begin{aligned}
 \chi_-&:=\sum_i\nu_i(1-s_i)(s_i+b)^2\\
       &=(1+ab)\bigl[1-b+ab-(1-a)(1+ab)N_3\bigr]\\
       &=\frac{2(1-b)(1+ab)}{(1+a)(1-ab)}
             \left(1-\frac{\sigma}{\sigma_{\max}}\right),\qquad
 \sigma_{\max}:=\frac{2g(1-b)}{1+ab}.
 \end{aligned}
\]
The last line follows by eliminating $N_3$ with the formula for $\chi$.
As $\chi,\chi_-\ge0$, the bounds are
\[
 -\ell I\prec E\prec\tau I,\qquad
 0\le\sigma\le\sigma_{\max}.
\]

\subsection{A variational bound for the mixed block}

We now bound $j$ in terms of the deformation $E$. Set
\[
 \begin{aligned}
 K&=I+E/\ell\succ0,& \gamma&=\frac{\sqrt{B_0/A_0}}{1+ab},\\
 L_0&=\frac{2B_0}{A_0(1+a)(1+ab)},&
 L&=L_0(1-\sigma/\sigma_{\max})\ge0 .
 \end{aligned}
\]
For a symmetric matrix $Z$ and a vector $q$ in the transverse space, put
\[
 \mathcal L=\tr(ZE)+q^\top j,\qquad
 \mathcal Q=\tr(Z^2 K)+\frac{2}{\ell}q^\top Zj+L\|q\|^2.
\]
Using $C_0=a^2C_2$, $C_1=aC_2$ and the formula for $\chi_-$ gives
\[
 \begin{aligned}
 \gamma\sum_i\nu_i(1-s_i)(s_i+b)y_i&=c_*j/\ell,\\
 \gamma^2\sum_i\nu_i(1-s_i)(s_i+b)^2&=c_*L .
 \end{aligned}
\]
Also $\sum_i\nu_i(s_i^2-b^2)y_i=(1-a^2b^2)C_2$.
Thus, with $d_i=Zy_i+\gamma(s_i+b)q$,
\[
 \mathcal L=-g\sum_i\nu_i(s_i-b)y_i^\top d_i,\qquad
 c_*\mathcal Q=\sum_i\nu_i(1-s_i)\|d_i\|^2.
\]
Since $\|y_i\|^2=(1-s_i)(1+s_i)$, weighted Cauchy--Schwarz yields
\[
 \mathcal L^2\le g^2\chi\,c_*\mathcal Q=\ell\sigma\mathcal Q .
\]
The linear form vanishes at either pole termwise, so no division by
$1-s_i$ at a pole is needed.

\stage{Optimizing the test vector}
For $\sigma>0$,
\[
 2\mathcal L-\mathcal Q\le
 2\mathcal L-\mathcal L^2/(\ell\sigma)\le\ell\sigma .
\]
Choose $Z=EK^{-1}$ and use $Z/\ell=I-K^{-1}$. The left side becomes
\[
 A_E+2q^\top K^{-1}j-L\|q\|^2,\qquad A_E=\tr(E^2K^{-1}).
\]
Maximizing over $q$ gives
\begin{equation}\label{coupling}
 A_E\le\ell\sigma,\qquad
 \|K^{-1}j\|^2\le L(\ell\sigma-A_E).
\end{equation}
For $L=0$, boundedness of the affine function of $q$ forces $j=0$.
For $\sigma=0$, \eqref{block-ratio} gives $\chi=0$ and the model
identities give $E=j=0$.

\subsection{Dimension two}

Here $b=1/2$ and $E=\sigma$ is scalar. By \eqref{gram},
$j^2\le x(\tau-\sigma)$. Consequently
\[
 \begin{aligned}
 \det\widehat F&\ge(1-x)(1+\sigma)-x(\tau-\sigma)\\
 &=1+\sigma[1-r(1+\tau)] .
 \end{aligned}
\]
The coefficient is positive,
\[
 1-r(1+\tau)=\frac{(1-e)(b^2e+b^2-be+b+2)}{8(1-be)}>0.
\]
Equality in \eqref{eq:normalized-determinant} is therefore equivalent to $\chi=0$.

\Needspace{12\baselineskip}
\subsection{Dimension three}

Let $b=1/3$. Define
\[
h=2\ell=\frac{(1-e)(3-e)}{3(1+e)},\quad
u=\frac{\sigma}{h},\quad
w=\frac{\sigma+2\det(E)/\ell}{h}.
\]

The general formulas reduce to
\[
0\le u\le\frac{3}{4-e},\qquad
\tau=\frac{2h}{3-e},\qquad
x=\frac{(1-e)(5-e)}{12}u,
\]
\[
L=\frac{(5-e)(1+e)}{2(3-e)}
             \left(\frac{3}{4-e}-u\right),\qquad
p:=\det E=\frac{h^2}{4}(w-u).
\]
Since $K=I+E/\ell$, we have $\ell\sigma-A_E=\ell\tr(EK^{-1})$.
Using $\operatorname{adj}K=(1+2u)I-2E/h$ gives
\[
\det K=1+u+w,\qquad
\ell\sigma-A_E=\frac{h^2w}{2(1+u+w)}.
\]
The lower bound on $w$ follows from \eqref{coupling}, and the upper
bound from $4\det E\le\sigma^2$. Thus
\[
0\le w\le u(1+u),\qquad
j^{\top}K^{-2}j\le\frac{Lh^2w}{2(1+u+w)}.
\]

\stage{Eliminating the coupling}
Set $R=\|j\|^2$, $\omega=j^\top Ej$ and $N_\tau=\tau I-E\succ0$.
Use $\operatorname{adj}N_\tau=(\tau-\sigma)I+E$ in the Schur complement
of \eqref{gram}. In the bound on $K^{-1}j$, expand
$(\operatorname{adj}K)^2$ using $E^2=\sigma E-pI$. This gives
\[
 \begin{aligned}
 (\tau-\sigma)R+\omega&\le x\det N_\tau,\\
 [(1+u)(1+4u)-w]R-\tfrac4h(1+u)\omega
    &\le\tfrac12 Lh^2w(1+u+w).
 \end{aligned}
\]
We need the combination $(1+\sigma)R-\omega$. Put
\[
\Delta=\frac{11-e}{3-e}(1+u)-w>0,
\qquad
\Lambda=\frac{4-h}{h}(1+u)+w>0.
\]
Indeed $h\le1$, $u\le1$ and
$\Delta\ge[(11-e)/(3-e)-u](1+u)>0$. To see the multipliers,
let $A_1=(1+u)(1+4u)-w$ and $B_1=4(1+u)/h$. Then
\[
 \Delta=A_1+B_1(\tau-\sigma),\qquad
 \Lambda=B_1(1+\sigma)-A_1.
\]
Multiply the preceding inequalities
by $\Lambda/\Delta$ and $(1+\tau)/\Delta$, respectively, and add to obtain
\[
 \begin{aligned}
 j^\top\operatorname{adj}(I+E)j
 &=(1+\sigma)R-\omega\\
 &\le\frac{x\det N_\tau\,\Lambda+(1+\tau)Lh^2w(1+u+w)/2}{\Delta}.
 \end{aligned}
\]

\stage{A quadratic on an interval}
Expand the determinant along the first block,
\[
 \det\widehat F=(1-x)(1+hu+p)-j^\top\operatorname{adj}(I+E)j.
\]
With $D_e=108(4-e)(3-e)(1+e)^2/(1-e)^2$, the last bound reads
\[
 \det\widehat F-1\ge\frac{W(e,u,w)}{D_e\Delta},
\]
where $\det N_\tau=\tau^2-\tau hu+p$ and
\[
 \begin{aligned}
 W/D_e={}&[(1-x)(1+hu+p)-1]\Delta\\
         &-x\det N_\tau\,\Lambda-\tfrac12(1+\tau)Lh^2w(1+u+w).
 \end{aligned}
\]
Substitution gives a quadratic polynomial in $w$ with leading coefficient
\[
 [w^2]W=(3-e)^2[(4-e)(25-e^2)u+21e-111]<0.
\]
Indeed $u\le3/(4-e)$ bounds the bracket by $-3(e-3)(e-4)<0$.
Concavity reduces the sign test to two endpoints,
\[
 \begin{aligned}
 W(e,u,0)&=8(4-e)(e^3-15e^2+59e+27)u(1+u),\\
 W(e,u,u(1+u))&=u(1+u)H(e,u).
 \end{aligned}
\]
The first is positive for $u>0$, since the cubic is at least $12$.
For the second endpoint, use $0\le u\le1$ and write
\[
 H(e,u)=(1-u)H_0+uH_*+u^2H_2+u^3H_3 ,
\]
where
\[
 \begin{aligned}
 H_0&=1377+925e-571e^2+71e^3-2e^4,\\
 H_*&=3(73+283e-17e^2-31e^3+4e^4),\\
 H_2&=(3-e)^2(89-29e-8e^2+2e^3),\\
 H_3&=(5-e)(4-e)(3-e)^2(5+e).
 \end{aligned}
\]
These four functions are positive. Indeed, on $[0,1]$ the first
three are bounded below by $1377-571-2$, $3(73-17-31)$ and
$52(3-e)^2$, respectively. Thus $H(e,u)>0$. Both endpoints give
$W>0$ for $u>0$. By concavity, $\det\widehat F>1$ unless $u=0$,
equivalently $\chi=0$.

\subsection{Completion of the proof}

For $n=2,3$ and $e<1$ we have proved
\[
 \det\widehat F\ge1,\qquad
 \det\widehat F=1\ \Longleftrightarrow\ \chi=0
 \ \Longleftrightarrow\ s_i\in\{-1,b\}\quad(\forall i).
\]
This completes Theorem~\ref{det}. At $e=1$ direct substitution gives
$a=t=\theta=0$, $c_0=\rho=1$ and $F=Q=I$ for every frame.

\section{Equality and the exact volume deficit}

\subsection{Three nonnegative losses}

Fix $n\ge2$, $0\le\eta<1$ and a supporting frame. For any
$c+AB$ feasible in \eqref{eq:primal}, let $M$ be the certificate of Section~3 and
$\xi_i$ the eigenvalues of $M^{1/2}AM^{1/2}$. Define
\[
 \begin{aligned}
 G_{\rm geom}&=\log\bigl(L_n(\eta)\det M\bigr)=\log\det\widehat F,\\
 G_{\rm cone}&=n-\tr(AM),\\
 G_{\rm mat}&=\tr(AM)-n-\log\det(AM)
             =\sum_i(\xi_i-1-\log\xi_i).
 \end{aligned}
\]
Theorem~\ref{det}, the support inequalities and $\log x\le x-1$
give nonnegativity in the three rows. Adding gives the exact deficit
\begin{equation}\label{eq:volume-deficit}
\boxed{\log\frac{L_n(\eta)}{\det A}
=G_{\rm geom}+G_{\rm cone}+G_{\rm mat}.}
\end{equation}
In particular the middle loss splits into two nonnegative sums,
\[
 G_{\rm cone}=\sum_r\alpha_r(\beta_r-g_r^\top c-\|Ag_r\|)
       +\sum_r\bigl(\alpha_r\|Ag_r\|-q_r^\top Ag_r\bigr).
\]
The first records support slack, the second the loss in Cauchy--Schwarz.

\Needspace{15\baselineskip}
\subsection{Equality for a general body}

\begin{thm}[Equality cases]\label{equality}
Let $J(K)=B$, $n\ge2$, $\|v\|=1$ and $0\le\eta<1$.
Write $E_\eta=c_\eta+A_\eta B$. The following are equivalent.
\begin{enumerate}
\item $w(K\cap H_\eta(v))=L_n(\eta)w(K)$.
\item $E_\eta\subseteq K$.
\item There is a supporting John frame $\mathcal U$ of $K$ with heights
in $\{-1,1/n\}$ such that
\begin{equation}\label{eq:extremal-bodies}
 \conv(B\cup E_\eta)\subseteq K\subseteq P_{\mathcal U}.
\end{equation}
\end{enumerate}
In this case $J(K\cap H_\eta(v))=E_\eta$, and every supporting
John frame of $K$ has the stated heights.
\end{thm}

\begin{proof}
Assume (i). Write $J(K\cap H_\eta(v))=c+AB$, $A=A^\top\succ0$,
and choose any supporting John frame of $K$. The optimizer is feasible
for \eqref{eq:primal} and $\det A=L_n(\eta)$. All three losses in
\eqref{eq:volume-deficit} vanish. By Theorem~\ref{det}, all heights of
this frame are $-1$ or $b$. Thus $F=F_0$ and \eqref{eq:model-inverse} gives
\[
 Q=M=A_\eta^{-1},\qquad O=I,\qquad
 G_{\rm mat}=0\ \Longrightarrow\ M^{1/2}AM^{1/2}=I .
\]
Hence $A=A_\eta$. Since every old weight $\alpha_i$ is positive,
$G_{\rm cone}=0$ forces each old support inequality to be tight.
The supports of $E_\eta$ at the pole and latitude are also one.
Subtracting gives
\[
 u_i^\top(c-c_\eta)=0\ \ (\forall i)
 \quad\Longrightarrow\quad
 \|c-c_\eta\|^2=\sum_i\lambda_i[u_i^\top(c-c_\eta)]^2=0 .
\]
This proves (iii) for every such frame. Clearly (iii) implies (ii).
Under (ii), $E_\eta$ also satisfies the cut, and its determinant
$L_n(\eta)$ attains the upper bound, proving (i).
\end{proof}

One can also read the height restriction directly from (ii).
For a unit supporting normal $u$ with $h_K(u)=1$, where $h_K$ is
the support function, put $s=u^\top v$. Then
\[
 0\le (1-u^\top c_\eta)^2-\|A_\eta u\|^2
    =\frac{1-\eta}{1-b}(1+s)(s-b).
\]
For a supporting frame the weighted sum of $(1+s_i)(s_i-b)$ is
$1-bn=0$. Thus every positive-weight term vanishes. If $K=P_{\mathcal U}$, the height
condition on the defining frame ensures (ii) by \eqref{eq:latitude-support}.
For a general body the existence of such a frame is insufficient.
For example, $B$ admits the lifted frame but cannot contain $E_\eta$
since $a_\perp>1$. At $\eta=1$ every normalized body attains equality.

\subsection{Extremizers beyond simplices}

In dimension three the transverse square frame gives the pyramid
\[
 K=\{(x,y,z):z\ge-1,\quad 2\sqrt2|x|+z\le3,\quad 2\sqrt2|y|+z\le3\}.
\]
It attains the bound for every cut $z\le\eta$, $0\le\eta\le1$.

More generally, let $L\subset v^\perp$ be a convex body with
$J(L)=B_{n-1}$. Consider the cone
\begin{equation}\label{eq:cone-examples}
K_L=\left\{zv+y:-1\le z\le n,\quad
y\in\frac{n-z}{\sqrt{n^2-1}}L\right\}.
\end{equation}
It contains $B_n$, since $B_{n-1}\subseteq L$ and
\[
 (n-z)^2-(n^2-1)(1-z^2)=(nz-1)^2\ge0 .
\]
For each supporting row $w_j^\top y\le1$ of $L$, the lifted row
$z+\sqrt{n^2-1}\,w_j^\top y\le n$ holds throughout $K_L$.
Together with $z\ge-1$, these rows give the frame \eqref{eq:latitude-frame},
so $J(K_L)=B_n$. For the round base, taking all unit $w_j\in v^\perp$
in these inequalities describes the round cone exactly.
Thus \eqref{eq:latitude-support} and the pole support give
\[
 c_\eta+A_\eta B\subseteq K_{B_{n-1}}\subseteq K_L .
\]
Theorem~\ref{equality} gives equality for $\eta<1$, and the case
$\eta=1$ is immediate. A regular simplex, a square and a ball as bases
give a regular simplex, a square pyramid and a circular cone.

\section{Consequences and limits of the theorem}

\subsection{Exact profiles and local expansions}
\[
\begin{array}{@{}c l@{}}
\toprule
 n & C_n(\eta),\quad 0\le\eta\le1\\
\midrule
 1 &(1+\eta)/2\\
 2 &(1+\eta)\sqrt{2-\eta}/2\\
 3 &(1+\eta)(3-\eta)/4\\
 \infty\ \text{(limit)} &(1+\eta)e^{(1-\eta)/2}/2\\
\bottomrule
\end{array}
\]
For $n\ge2$, logarithmic differentiation gives
\[
 \begin{aligned}
 (\log C_n)'(\eta)&=\frac1{1+\eta}-\frac{n-1}{2(n-\eta)}
 =\frac{(n+1)(1-\eta)}{2(1+\eta)(n-\eta)},\\
 (\log C_n)''(\eta)&=-\frac1{(1+\eta)^2}-\frac{n-1}{2(n-\eta)^2}<0 .
 \end{aligned}
\]
Thus $C_n$ increases strictly on $[0,1)$ and its logarithm is strictly
concave. Expanding at the two ends, for fixed $n\ge2$,
\[
 \begin{aligned}
 \log C_n(\eta)&=\log R_n+\frac{n+1}{2n}\eta
 -\left(\frac12+\frac{n-1}{4n^2}\right)\eta^2+O(\eta^3),\\
 -\log C_n(1-\delta)&=\frac{n+1}{8(n-1)}\delta^2+O(\delta^3).
 \end{aligned}
\]
The loss at tangency is quadratic in the cut depth $\delta=1-\eta$.
In dimension one the loss is linear.

\subsection{The sharp bound independent of dimension}

For $m=n-1\ge1$ the transverse factor satisfies
\[
 \left(1+\frac{1-\eta}{m}\right)^{m/2}
 \nearrow e^{(1-\eta)/2}\qquad(m\to\infty).
\]
Therefore
\begin{equation}\label{eq:uniform-bound}
\boxed{\sup_{n\ge1}C_n(\eta)
=\frac{1+\eta}{2}e^{(1-\eta)/2}.}
\end{equation}
Indeed, for $z=(1-\eta)/m>0$ the derivative of
$m\log(1+(1-\eta)/m)$ in $m$ is $\log(1+z)-z/(1+z)>0$.
For $\eta<1$ every finite-dimensional value, including $C_1(\eta)$,
lies strictly below the supremum. For example,
\[
 \sup_n C_n(0)=\frac{\sqrt e}{2},\qquad
 C_3(1/2)=\frac{15}{16},\qquad
 \sup_n C_n(1/2)=\frac34e^{1/4}.
\]

\Needspace{15\baselineskip}
\subsection{Certified center error and localization}

Let $J(K)=c_{\rm old}+TB$. Suppose the error of $\widehat c$ in the
John metric is at most $\varepsilon$. For a cut $H=\{x:g^\top x\le
g^\top\widehat c\}$ with $g\ne0$ and $K\cap H$ of nonempty interior,
\eqref{eq:affine-offset} gives
\[
 |\eta|=\left|
 \left\langle \frac{T^\top g}{\|T^\top g\|},
 T^{-1}(\widehat c-c_{\rm old})\right\rangle\right|
 \le\|T^{-1}(\widehat c-c_{\rm old})\|\le\varepsilon .
\]
For $\varepsilon\le1$ the normalized retained set lies in the one
with offset $\varepsilon$, even when $\eta<0$. For $\varepsilon>1$ use
$K\cap H\subseteq K$ and $C_n(1)=1$. Thus for
$\bar\eta=\min\{\varepsilon,1\}$,
\[
\frac{w(K\cap H)}{w(K)}\le C_n(\bar\eta)
\le\frac{1+\bar\eta}{2}e^{(1-\bar\eta)/2}.
\]
The first inequality is sharp. On the extremizing simplex in John
position take $\widehat c=\bar\eta v$ and retain $v^\top x\le\bar\eta$.

\stage{Volume accuracy and center accuracy}
If $\widehat c$ is the center of an ellipsoid $\widehat E\subseteq K$,
the relative-volume estimate of Tarasov, Khachiyan and
Èrlikh \cite{tke} (see also \cite[Lemma~6.2.3]{goh}) gives
\[
 \vol_n\widehat E\ge\gamma\,w(K)
 \quad\Longrightarrow\quad
 \frac{w(K\cap H)}{w(K)}\le\frac{0.843}{\gamma^2},
 \qquad 0<\gamma\le1 .
\]
Here $\gamma$ is a lower bound on the volume fraction. To see why
the polytope estimate suffices, translate $c_{\rm old}$ to zero.
For $\delta>0$ take a polytope $K\subseteq P_\delta\subseteq(1+\delta)K$.
Such a polytope is obtained by separating each point of
$\partial((1+\delta)K)$ from $K$ and using a finite subcover of the
boundary by the excluded open halfspaces. Since
$w(P_\delta)\le(1+\delta)^nw(K)$, the volume fraction in $P_\delta$
is at least $\gamma/(1+\delta)^n$. Applying the estimate to $P_\delta$ gives
\[
 \frac{w(K\cap H)}{w(K)}
 \le \frac{w(P_\delta\cap H)}{w(P_\delta)}\,\frac{w(P_\delta)}{w(K)}
 \le \frac{0.843}{\gamma^2}(1+\delta)^{3n}.
\]
Let $\delta\downarrow0$.

For a polytope, a feasible primal--dual gap $G$ in log volume gives
$\gamma=e^{-G}$ \cite[(5.17)]{central}. The distinction is visible
even for concentric ellipsoids. For $0<s<1$, the ellipsoid
$c_{\rm old}+sTB$ has volume fraction $s^n$ and zero center error.

\stage{Successive cuts}
Wada and Fujisaki \cite{wada} use cuts through ellipsoid
centers in a randomized algorithm. For any sequence of cuts, suppose
the John ellipsoid is recomputed at each step and all normalized
offsets satisfy $\eta_j\le\bar\eta$ with $0\le\bar\eta<1$.
Inclusion in the cut at $\bar\eta$ applies even if $\eta_j<0$.
If the retained bodies contain ellipsoids of volume at least $V_*>0$,
\[
 V_*\le w(K_N)\le C_n(\bar\eta)^Nw(K_0).
\]
It follows that
\[
N\le\frac{\log(w(K_0)/V_*)}{-\log C_n(\bar\eta)}.
\]
This estimate counts cuts. For polytopes, Khachiyan and Todd \cite{kt}
and Anstreicher \cite{anstreicher} analyze the cost of approximating the
ellipsoid. Zhang and Gao \cite{zhang} develop primal--dual methods for
this computation.

\subsection{Why the sign and range matter}

The halfspace $H_1(v)$ contains $B$. At the opposite tangent plane,
$H_{-1}(v)$ retains only the point $-v$ of $B$. Primak and
Kheyfets~\cite{primak} use this exterior halfspace in their method.

Orient a regular simplex with a vertex at $-nv$ and its opposite
facet on $v^\top x=1$. The cut $v^\top x\le-1$ leaves a homothetic
simplex of scale $(n-1)/(n+1)$. For $n\ge2$,
\[
 \frac{w(K\cap H_{-1}(v))}{w(K)}
 =\left(\frac{n-1}{n+1}\right)^n>0,\qquad L_n(-1)=0
\]
under formal substitution in \eqref{eq:contraction}. For a negative offset
with nonempty retained interior, inclusion still gives the upper
bound $C_n(0)$.

\paragraph{Use of generative AI.}
ChatGPT assisted with developing and checking mathematical arguments,
including the pointwise monotonicity estimate, and with drafting and
revising the exposition.

\clearpage
\markboth{References}{}
\phantomsection

\end{document}